\documentclass{amsart}
\usepackage{graphicx}
\usepackage{epstopdf}
\usepackage[colorlinks,allcolors=blue]{hyperref}
\usepackage{amsmath,amssymb,mathtools,dsfont,mathrsfs}
\usepackage{array,booktabs}

\allowdisplaybreaks

\newcommand\MeijerG[7]{G^{#1,#2}_{#3,#4} \left( #5\,\middle|\,\begin{matrix} #6 \\[0.5ex] #7 \end{matrix}\right)}
\newcommand\HyperGeom[5]{{}_{#1}F_{#2} \left(\begin{matrix} #4 \\ #5 \end{matrix}\,\middle|\,#3\right)}
\newcommand\HyperGeomReg[5]{{}_{#1}\mathbf{F}_{#2} \left(\begin{matrix} #4 \\[0.5ex] #5 \end{matrix}\,\middle|\,#3\right)}
\newcommand{\lconddots}{\mathinner{.\mkern-0mu.\mkern-0mu.}}

\makeatletter
\newcommand{\stirling}[2]{\genfrac{\{}{\}}{0pt}{}{#1}{#2}}
\newcommand{\dstirling}[2]{\genfrac{\{}{\}}{0pt}{0}{#1}{#2}}
\makeatother

\usepackage[capitalize,nameinlink]{cleveref}

\numberwithin{equation}{section}

\Crefname{figure}{Figure}{Figures}

\crefformat{equation}{\textup{#2(#1)#3}}
\crefrangeformat{equation}{\textup{#3(#1)#4--#5(#2)#6}}
\crefmultiformat{equation}{\textup{#2(#1)#3}}{ and \textup{#2(#1)#3}}
{, \textup{#2(#1)#3}}{, and \textup{#2(#1)#3}}
\crefrangemultiformat{equation}{\textup{#3(#1)#4--#5(#2)#6}}%
{ and \textup{#3(#1)#4--#5(#2)#6}}{, \textup{#3(#1)#4--#5(#2)#6}}{, and \textup{#3(#1)#4--#5(#2)#6}}

\crefdefaultlabelformat{#2\textup{#1}#3}

\begin{document}

\title[Indefinite integrals of Anger and Weber functions]{Indefinite integrals involving Anger and Weber functions with respect to the argument}

\author{Aleksey V. Kargovsky}
\email{kargovsky@yumr.phys.msu.ru}
\address{Faculty of Physics, Lomonosov Moscow State University, Leninskie Gory, 119992 Moscow, Russia}


\begin{abstract}
Some new indefinite integrals involving the Anger and Weber functions, the argument of which depends on the integration variable, as well as elementary and several special functions, such as the cylinder functions and the Lommel functions of the first and second kind, are derived using real and complex analysis.
\end{abstract}

\maketitle

\section{Introduction and preliminaries}

The Anger and Weber functions are respectively defined by \cite[Section 10.1]{Wat95}
\begin{equation}
\mathbf{J}_\nu(z)=\frac{1}{\pi}\int_0^\pi{\cos(\nu t - z \sin t)\;dt},\label{J}
\end{equation}
and
\begin{equation}
\mathbf{E}_\nu(z)=\frac{1}{\pi}\int_0^\pi{\sin(\nu t - z \sin t)\;dt}.\label{E}
\end{equation}

Each of them is an entire function of $z$ and $\nu$. 

Although the Anger and Weber functions were introduced in a purely mathematical context, they can be used in problems involving dipole scattering \cite{Dat94}. In his theory of ion waves \cite{Ber58}, Bernstein proposed a class of functions closely related to Anger-type functions. In \cite{Dat94} the generalization of the Anger and Weber functions to the case of several variables is discussed, as well as their application to the description of the properties of relativistic electron radiation in a magnetic undulator.

The Anger and Weber functions obey the inhomogeneous Bessel differential equation \cite[Section 10.12]{Wat95}
\begin{equation}
z^2 w^{\prime\prime}(z)+z w^{\prime}(z)+\left(z^2-\nu^2\right)w(z)=f(\nu,z),\label{DE}
\end{equation}
where the corresponding inhomogeneous part for the Anger function is
\begin{equation}
f(\nu,z)=\frac{z-\nu}{\pi}\sin \pi\nu,\label{DE:J}
\end{equation}
and for the Weber function
\begin{equation}
f(\nu,z)=-\frac{z+\nu}{\pi}-\frac{z-\nu}{\pi}\cos{\pi\nu}.\label{DE:E}
\end{equation}

The Maclaurin series for $\mathbf{J}_{\nu}(z)$ and $\mathbf{E}_{\nu}(z)$ are expressed as~\cite[Section 10.1]{Wat95}
\begin{equation}
\mathbf{J}_{\nu}(z)=\cos {\frac{\pi\nu}{2}}\,A(\nu,z)+\sin {\frac{\pi\nu}{2}}\,B(\nu,z),\label{JS}
\end{equation}
\begin{equation}
\mathbf{E}_{\nu}(z)=\sin {\frac{\pi\nu}{2}}\,A(\nu,z)-\cos {\frac{\pi\nu}{2}}\,B(\nu,z),\label{ES}
\end{equation}
where
\begin{equation}
A(\nu,z)=\sum_{k=0}^\infty\frac{(-1)^k\left(\frac{z}{2}\right)^{2k}}{\Gamma\left(k+\frac{\nu}{2}+1\right)\Gamma\left(k-\frac{\nu}
{2}+1\right)},\label{S1}
\end{equation}
\begin{equation}
B(\nu,z)=\sum_{k=0}^\infty\frac{(-1)^k\left(\frac{z}{2}\right)^{2k+1}}{\Gamma\left(k+\frac{\nu}{2}+\frac{3}{2}\right)\Gamma\left(k-\frac{\nu}
{2}+\frac{3}{2}\right)}\label{S2}.
\end{equation}
These expansions converge absolutely for all finite values of $z$.

The Anger and Weber functions satisfy the following recurrence relations \cite[Section 10.12, Equations (1) and (5)]{Wat95}:
\begin{equation}
\mathbf{J}_{\nu-1}(z)+\mathbf{J}_{\nu+1}(z)=\frac{2\nu}{z}\,\mathbf{J}_{\nu}(z)-\frac{2}{\pi z}\,\sin{\pi \nu},\label{Jrec}
\end{equation}
\begin{equation}
\mathbf{E}_{\nu-1}(z)+\mathbf{E}_{\nu+1}(z)=\frac{2\nu}{z}\,\mathbf{E}_{\nu}(z)-\frac{2}{\pi z}\,(1-\cos{\pi\nu}).\label{Erec}
\end{equation}

Connections of $\mathbf{J}_{\nu}(z)$ and $\mathbf{E}_{\nu}(z)$ to Bessel and related functions are \cite[Equations (12.3.2), (12.3.6), and (12.3.7)]{AS}
\begin{equation}
\mathbf{J}_n(z)=J_n(z)\qquad[n\in\mathbb{Z}],\label{spec:Jnz}
\end{equation}
\begin{equation}
\mathbf{E}_{n}(z)=-\mathbf{H}_{n}(z)+\frac{1}{\pi}\sum_{k=0}^{\left\lfloor\frac{n-1}{2}\right\rfloor}\frac{\Gamma\left(k+\frac{1}{2}\right)}{\Gamma\left(n+\frac{1}{2}-k\right)}\left(\frac{z}{2}\right)^{n-2k-1}\quad[n\in\mathbb{N}_0],\label{spec:Enz}
\end{equation}
\begin{equation}
\mathbf{E}_{-n}(z)=-\mathbf{H}_{-n}(z)-\frac{(-1)^n}{\pi}\sum_{k=0}^{\left\lfloor\frac{n-1}{2}\right\rfloor}\frac{\Gamma\left(n-k-\frac{1}{2}\right)}{\Gamma\left(k+\frac{3}{2}\right)}\left(\frac{z}{2}\right)^{-n+2k+1}\quad[n\in\mathbb{N}_0],\label{spec:E-nz}
\end{equation}
where $J_\nu(z)$ is the Bessel function of the first kind, and $\mathbf{H}_\nu(z)$ is the Struve function.

The derivatives of the Anger and Weber functions with respect to the argument are given by \cite[Section 10.12, Equations (2)--(4) and (6)--(8)]{Wat95}
\begin{equation}
2\mathbf{J}_{\nu}^{\prime}(z)=\mathbf{J}_{\nu-1}(z)-\mathbf{J}_{\nu+1}(z),\label{JD1}
\end{equation}
\begin{equation}
2\mathbf{E}_{\nu}^{\prime}(z)=\mathbf{E}_{\nu-1}(z)-\mathbf{E}_{\nu+1}(z),\label{ED1}
\end{equation}
\begin{equation}
z\mathbf{J}_{\nu}^{\prime}(z)\pm\nu\mathbf{J}_{\nu}(z)=\pm z\mathbf{J}_{\nu\mp 1}(z)\pm\frac{\sin{\pi\nu}}{\pi},\label{JD2}
\end{equation}
\begin{equation}
z\mathbf{E}_{\nu}^{\prime}(z)\pm\nu\mathbf{E}_{\nu}(z)=\pm z\mathbf{E}_{\nu\mp 1}(z)\pm\frac{1-\cos{\pi\nu}}{\pi}.\label{ED2}
\end{equation}

Indefinite integrals containing the Anger and Weber functions have been considered relatively rarely in the literature.
For example, in the comprehensive and exhaustive classical monograph by Prudnikov et al. there are only two such integrals \cite[Section 1.5]{Pru90}.
A couple of integrals involving products of Bessel functions combined with Anger and Weber functions can be found in \cite{Con17}.
Two more integrals of the Anger function are given in \cite[Section 2.6]{Ape20}.

In this paper, we derive new indefinite integrals including both single Anger and Weber functions and their products, as well as elementary and special functions, such as the cylinder functions and the Lommel functions of the first and second kind, with respect to their argument.

The paper is organized as follows. 
Indefinite integrals containing a single Anger or Weber function are obtained in \cref{res1}.
In \cref{res2} we present integrals involving the product of two Anger or Weber functions.
Particular cases of the integrals under consideration and concluding remarks are given in \cref{conclusion}.

\section{Integrals involving a single Anger/Weber function\label{res1}}

Let us rewrite identities \cref{JS,ES} in an equivalent form as follows: 
\begin{equation}\label{JFR}
\mathbf{J}_\nu(z)=\sin{\frac{\pi\nu}{2}}\,\frac{z}{2}\,\HyperGeomReg{1}{2}{-\frac{z^2}{4}}{1}{\frac{3-\nu}{2},\frac{3+\nu}{2}}
+\cos{\frac{\pi\nu}{2}}\,\HyperGeomReg{1}{2}{-\frac{z^2}{4}}{1}{\frac{2-\nu}{2},\frac{2+\nu}{2}},
\end{equation}
and
\begin{equation}\label{EFR}
\mathbf{E}_\nu(z)=-\cos{\frac{\pi\nu}{2}}\,\frac{z}{2}\,\HyperGeomReg{1}{2}{-\frac{z^2}{4}}{1}{\frac{3-\nu}{2},\frac{3+\nu}{2}}
+\sin{\frac{\pi\nu}{2}}\,\HyperGeomReg{1}{2}{-\frac{z^2}{4}}{1}{\frac{2-\nu}{2},\frac{2+\nu}{2}},
\end{equation}
where $\HyperGeomReg{p}{q}{z}{a_1,\lconddots,a_p}{b_1,\lconddots,b_q}=\HyperGeom{p}{q}{z}{a_1,\lconddots,a_p}{b_1,\lconddots,b_q}\Big/{\prod\limits_{i=1}^q \Gamma(b_i)}$ and $\HyperGeom{p}{q}{z}{a_1,\lconddots,a_p}{b_1,\lconddots,b_q}$ are the generalized hypergeometric functions in regularized and standard forms, respectively.

First, we consider indefinite integrals of products of the Anger or Weber function and a power function.
Below we assume that the powers take their principal values.

Using \cite[Equation (1.16.1.1)]{Pru90}, we have
\begin{equation}\label{I:FR:1}
\int z^{\alpha-1}\,\HyperGeomReg{1}{2}{-\frac{z^2}{4}}{1}{b,c}\,dz=\frac{z^\alpha}{2}\,\Gamma\left(\frac \alpha 2\right)\,\HyperGeomReg{2}{3}{-\frac{z^2}{4}}{\frac{\alpha}{2},1}{\frac{\alpha}{2}+1,b,c},
\end{equation}
where $\alpha$ is not a negative even integer or zero.
In the latter case, we can proceed as follows. The function ${}_1\mathbf{F}_2(\cdot)$ can be expressed as a Meijer $G$-function \cite[Section 5.2, Equation (14)]{Luk69a}:
\begin{equation}\label{FRG}
\HyperGeomReg{1}{2}{-\frac{z^2}{4}}{1}{b,c}=\MeijerG{1}{1}{1}{3}{\frac{z^2}{4}}{0}{0, 1-b, 1-c}.
\end{equation}

Let $0\leqslant m\leqslant q$ and $1\leqslant n\leqslant p$. Using \cite[Section 5.4, Equations (2), (8), and (16)]{Luk69a}, we get
\begin{multline}\label{GD}
\frac{d}{dz}\left[z^c\,\MeijerG{m+1}{n}{p+1}{q+1}{z}{a_1,\ldots,a_p,1-c}{-c, b_1,\ldots,b_q}\right]\\
=z^{c-1}\left[(c+a_1-1)\,\MeijerG{m+1}{n}{p+1}{q+1}{z}{a_1,\ldots,a_p,1-c}{-c, b_1,\ldots,b_q}\right.\\
\left.+\MeijerG{m+1}{n}{p+1}{q+1}{z}{a_1-1,a_2,\ldots,a_p,1-c}{-c, b_1,\ldots,b_q}\right]\\
=-z^{c-1}\,\MeijerG{m+1}{n}{p+1}{q+1}{z}{a_1,\ldots,a_p,1-c}{1-c, b_1,\ldots,b_q}=-z^{c-1}\,\MeijerG{m}{n}{p}{q}{z}{a_1,\ldots,a_p}{b_1,\ldots,b_q},
\end{multline}
where $(a_k+c)$ and $(a_k-b_j)$ are not positive integers for all $k=1,\ldots,n$ and $j=1,\ldots,m$.

Then, we can write for $\frac{\alpha}{2}\notin\mathbb{N}$
\begin{equation}\label{I:FR:2}
\int z^{\alpha-1}\,\HyperGeomReg{1}{2}{-\frac{z^2}{4}}{1}{b,c}\,dz=-\frac{z^\alpha}{2}\,\MeijerG{2}{1}{2}{4}{\frac{z^2}{4}}{0,1-\frac \alpha 2}{0, -\frac \alpha 2,1-b, 1-c}.
\end{equation}

Using \cref{JFR,I:FR:1,I:FR:2}, we obtain
\begin{subequations}\label{I:J:1}
\begin{multline}\label{I:J:1a}
\int z^{\alpha-1}\,\mathbf{J}_\nu(z)\,dz=\frac{z^\alpha}{2}\left[\sin{\frac{\pi\nu}{2}}\,\Gamma\left(\frac {1+\alpha}{2}\right)\,\frac{z}{2}\,\HyperGeomReg{2}{3}{-\frac{z^2}{4}}{\frac{1+\alpha}{2},1}{\frac{3+\alpha}{2},\frac{3-\nu}{2},\frac{3+\nu}{2}}\right.\\
\left.+\cos{\frac{\pi\nu}{2}}\,\Gamma\left(\frac {\alpha}{2}\right)\,\HyperGeomReg{2}{3}{-\frac{z^2}{4}}{\frac{\alpha}{2},1}{\frac{2+\alpha}{2},\frac{2-\nu}{2},\frac{2+\nu}{2}}\right]\qquad[\alpha\notin\mathbb{Z}\backslash\mathbb{N}],
\end{multline}
and
\begin{multline}\label{I:J:1b}
\int z^{-n}\,\mathbf{J}_\nu(z)\,dz=-\frac{z^{1-n}}{2}\left[\sin{\frac{\pi\nu}{2}}\,\frac{z}{2}\,\MeijerG{2}{1}{2}{4}{\frac{z^2}{4}}{0,\frac{n}{2}}{0, \frac {n-2}{2},\frac{\nu-1}{2},-\frac{\nu+1}{2}}\right.\\
\left.+\cos{\frac{\pi\nu}{2}}
\,\MeijerG{2}{1}{2}{4}{\frac{z^2}{4}}{0,\frac{1+n}{2}}{0, \frac {n-1}{2},\frac{\nu}{2},-\frac{\nu}{2}}\right]\qquad[n\in\mathbb{N}].
\end{multline}
\end{subequations}

Similarly, according to \cref{EFR}, we get
\begin{subequations}\label{I:E:1}
\begin{multline}\label{I:E:1a}
\int z^{\alpha-1}\,\mathbf{E}_\nu(z)\,dz=\frac{z^\alpha}{2}\left[-\cos{\frac{\pi\nu}{2}}\,\Gamma\left(\frac {1+\alpha}{2}\right)\,\frac{z}{2}\,\HyperGeomReg{2}{3}{-\frac{z^2}{4}}{\frac{1+\alpha}{2},1}{\frac{3+\alpha}{2},\frac{3-\nu}{2},\frac{3+\nu}{2}}\right.\\
\left.+\sin{\frac{\pi\nu}{2}}\,\Gamma\left(\frac {\alpha}{2}\right)\,\HyperGeomReg{2}{3}{-\frac{z^2}{4}}{\frac{\alpha}{2},1}{\frac{2+\alpha}{2},\frac{2-\nu}{2},\frac{2+\nu}{2}}\right]\qquad[\alpha\notin\mathbb{Z}\backslash\mathbb{N}],
\end{multline}
and
\begin{multline}\label{I:E:1b}
\int z^{-n}\,\mathbf{E}_\nu(z)\,dz=\frac{z^{1-n}}{2}\left[\cos{\frac{\pi\nu}{2}}\,\frac{z}{2}\,\MeijerG{2}{1}{2}{4}{\frac{z^2}{4}}{0,\frac{n}{2}}{0, \frac {n-2}{2},\frac{\nu-1}{2},-\frac{\nu+1}{2}}\right.\\
\left.-\sin{\frac{\pi\nu}{2}}
\,\MeijerG{2}{1}{2}{4}{\frac{z^2}{4}}{0,\frac{1+n}{2}}{0, \frac {n-1}{2},\frac{\nu}{2},-\frac{\nu}{2}}\right]\qquad[n\in\mathbb{N}].
\end{multline}
\end{subequations}

Using the representations \cite[Equation (8.4.26.1)]{Pru90} (cf. \cref{JFR,EFR} with \cite[Section 5.2, Equation (7)]{Luk69a})
\begin{equation}\label{JEG}
\stirling{\mathbf{J}_\nu(z)}{\mathbf{E}_\nu(z)}=\MeijerG{2}{2}{3}{5}{\frac{z^2}{4}}{0,\frac{1}{2},\frac{3-2\nu\mp 1}{4}}{0,\frac{1}{2}, \frac{\nu}{2},-\frac{\nu}{2},\frac{3-2\nu\mp 1}{4}},
\end{equation}
the integrals \cref{I:J:1a,I:J:1b,I:E:1a,I:E:1b} can be expressed through a single Meijer $G$-function:
\begin{subequations}\label{I:JE:1}
\begin{multline}\label{I:JE:1a}
\int z^{\alpha-1}\,\stirling{\mathbf{J}_\nu(z)}{\mathbf{E}_\nu(z)}\,dz=
\frac{z^\alpha}{2}\,\MeijerG{2}{3}{4}{6}{\frac{z^2}{4}}{0,\frac{1}{2},1-\frac{\alpha}{2},\frac{3-2\nu\mp 1}{4}}{0,\frac{1}{2}, -\frac{\alpha}{2},\frac{\nu}{2},-\frac{\nu}{2},\frac{3-2\nu\mp 1}{4}}\\
\quad[\alpha\notin\mathbb{Z}\backslash\mathbb{N}],
\end{multline}
and
\begin{multline}\label{I:JE:1b}
\int z^{-n}\,\stirling{\mathbf{J}_\nu(z)}{\mathbf{E}_\nu(z)}\,dz=
-\frac{z^{1-n}}{2}\,\MeijerG{3}{2}{4}{6}{\frac{z^2}{4}}{0,\frac{1}{2},\frac{1+n}{2},\frac{3-2\nu\mp 1}{4}}{0,\frac{1}{2}, \frac{n-1}{2},\frac{\nu}{2},-\frac{\nu}{2},\frac{3-2\nu\mp 1}{4}}\\
\quad[n\in\mathbb{N}].
\end{multline}
\end{subequations}

Putting $\alpha=2\pm\nu$ into \cref{I:J:1a,I:E:1a}, after some algebra we have
\begin{equation}\label{I:J:2}
\int z^{1\pm\nu}\,\mathbf{J}_\nu(z)\,dz=z^{1\pm\nu}\left(\pm\mathbf{J}_{\nu\pm 1}(z)+\frac{\sin{\pi\nu}}{\pi(1\pm\nu)}\right),
\end{equation}
\begin{equation}\label{I:E:2}
\int z^{1\pm\nu}\,\mathbf{E}_\nu(z)\,dz=z^{1\pm\nu}\left(\pm\mathbf{E}_{\nu\pm 1}(z)-\frac{1+\cos{\pi\nu}}{\pi(1\pm\nu)}\right).
\end{equation}
These formulas for $\nu=\mp1$ should be understood in sense of a limit.
Note that the same result can be obtained directly from \cref{JD2,ED2}.

Next, we will consider more complex integrals, representable in the form \cite{Son80}
\begin{equation}\label{Son}
\int z^{1+\nu}\,f(z)\,\mathbf{J}_\nu(z)\,dz=z^{1+\nu}\,[\rho(z)\,\mathbf{J}_{\nu}(z)+\sigma(z)\,\mathbf{J}_{\nu+ 1}(z)]+\tau(z).
\end{equation}
Differentiating both sides of \cref{Son} with respect to $z$, we get
\begin{multline}
z^{1+\nu}f(z)\,\mathbf{J}_\nu(z)=z^{1+\nu}\biggl\{\left[\frac{2\nu+1}{z}\rho(z)+\rho^\prime(z)+\sigma(z)\right]\mathbf{J}_{\nu}(z)\\
+\left[\sigma^\prime(z)-\rho(z)\right]\mathbf{J}_{\nu+ 1}(z)\biggr\}
+\tau^\prime(z)-z^\nu\,\frac{\sin{\pi\nu}}{\pi}\left[\rho(z)+\sigma(z)\right].
\end{multline}

We choose $\rho(z)$ and $\tau(z)$ such that $f(z)$ does not depend explicitly on the Anger functions:
\begin{equation}
\rho(z)=\sigma^\prime(z),
\end{equation}
\begin{equation}
\tau^\prime(z)=z^\nu\,\frac{\sin{\pi\nu}}{\pi}\left[\sigma^\prime(z)+\sigma(z)\right],
\end{equation}
\begin{equation}
f(z)=\sigma^{\prime\prime}(z)+\frac{2\nu+1}{z}\sigma^\prime(z)+\sigma(z).
\end{equation}

Thus, we have
\begin{multline}\label{I:J:3}
\int z^{1+\nu}\,\left[\sigma^{\prime\prime}(z)+\frac{2\nu+1}{z}\sigma^\prime(z)+\sigma(z)\right]\mathbf{J}_\nu(z)\,dz\\
=z^{1+\nu}\,[\sigma^\prime(z)\,\mathbf{J}_{\nu}(z)+\sigma(z)\,\mathbf{J}_{\nu+ 1}(z)]
+\frac{\sin{\pi\nu}}{\pi}\int z^\nu\left[\sigma^\prime(z)+\sigma(z)\right]\,dz.
\end{multline}

Analogous expression for the Weber functions is
\begin{multline}\label{I:E:3}
\int z^{1+\nu}\,\left[\sigma^{\prime\prime}(z)+\frac{2\nu+1}{z}\sigma^\prime(z)+\sigma(z)\right]\mathbf{E}_\nu(z)\,dz\\
=z^{1+\nu}\,[\sigma^\prime(z)\,\mathbf{E}_{\nu}(z)+\sigma(z)\,\mathbf{E}_{\nu+ 1}(z)]\\
+\frac{1-\cos{\pi\nu}}{\pi}\int z^\nu\,\sigma^\prime(z)\,dz-\frac{1+\cos{\pi\nu}}{\pi}\int z^\nu\,\sigma(z)\,dz.
\end{multline}

Let us present several special cases of the obtained expressions.

(I) With $\sigma(z)=e^{\pm iz}$, from \cref{I:J:3} we find for $\nu\neq-1/2$
\begin{multline}\label{I:J:3exp}
\int z^{\nu}\,e^{\pm iz}\,\mathbf{J}_\nu(z)\,dz=\frac{z^{1+\nu}}{2\nu+1}\,e^{\pm iz}\,\left[\mathbf{J}_{\nu}(z)\mp i\mathbf{J}_{\nu+ 1}(z)\right]\\
-\frac{\sin{\pi\nu}}{\pi(2\nu+1)}(1\mp i)\,e^{\pm i\pi(\nu+1)/2}\,\Gamma\left(1+\nu,\,\mp i z\right),
\end{multline}
where the incomplete Gamma function $\Gamma(\alpha,z)$ has its principal value.

(II) Substituting $\sigma(z)=\dstirling{\sin{z}}{\cos{z}}$ into \cref{I:J:3}, we get
\begin{multline}\label{I:J:3sincos}
\int z^{\nu}\,\stirling{\cos{z}}{\sin{z}}\,\mathbf{J}_\nu(z)\,dz=\frac{z^{1+\nu}}{2\nu+1}\,\left[\stirling{\cos{z}}{\sin{z}}\,\mathbf{J}_{\nu}(z)\pm\stirling{\sin{z}}{\cos{z}}\,\mathbf{J}_{\nu+ 1}(z)\right]\\
+\frac{\sin{\pi\nu}}{\pi(2\nu+1)}\frac{i\mp 1}{2}\left[e^{i\pi(\nu+1)/2}\,\Gamma\left(1+\nu,\,-iz\right)\pm e^{-i\pi\nu/2}\,\Gamma\left(1+\nu,\,iz\right)\right],
\end{multline}
where $\nu\neq-1/2$ and the incomplete Gamma functions take their principal values.

(III) Let $\sigma(z)$ be the principal branch of logarithm function, then
\begin{multline}\label{I:J-E:3ln}
\int z^{1+\nu}\,\ln{z}\,\stirling{\mathbf{J}_\nu(z)}{\mathbf{E}_\nu(z)}\,dz=-2\nu\int z^{\nu-1}\,\stirling{\mathbf{J}_\nu(z)}{\mathbf{E}_\nu(z)}\,dz\\
+z^{1+\nu}\,\left[\frac{1}{z}\,\stirling{\mathbf{J}_\nu(z)}{\mathbf{E}_\nu(z)}+\ln{z}\,\stirling{\mathbf{J}_{\nu+ 1}(z)}{\mathbf{E}_{\nu+ 1}(z)}\right]\\
+\frac{z^\nu}{\pi\nu}\stirling{\sin{\pi\nu}}{1-\cos{\pi\nu}}
\pm\frac{z^{1+\nu}}{\pi(\nu+1)}\left(\ln{z}-\frac{1}{\nu+1}\right)\stirling{\sin{\pi\nu}}{1+\cos{\pi\nu}},
\end{multline}
where $\nu\neq0,-1$.

(IV) We denote the nontrivial linear combination of Bessel functions of the first, second, and third kind as $\mathscr{C}_\mu(z)=c_1 J_\mu(z)+c_2 Y_\mu(z)+c_3 H^{(1)}_\mu(z)+c_4 H^{(2)}_\mu(z)$, the complex coefficients $c_i$ in which are independent of $z$ and $\mu$, and consider its principal branch. Assume that $\sigma(z)=\mathscr{C}_0(z)$. Then, in accordance with the homogeneous Bessel differential equation \cite[Equation (9.1.1)]{AS} and the relation \cite[Equation (9.1.27)]{AS}, we have for $\nu\neq 0$
\begin{multline}\label{I:J-E:3C}
\int z^{\nu}\,\mathscr{C}_1(z)\,\stirling{\mathbf{J}_\nu(z)}{\mathbf{E}_\nu(z)}\,dz=\frac{z^{1+\nu}}{2\nu}\,\left[\mathscr{C}_1(z)\,\stirling{\mathbf{J}_\nu(z)}{\mathbf{E}_\nu(z)}-\mathscr{C}_0(z)\,\stirling{\mathbf{J}_{\nu+ 1}(z)}{\mathbf{E}_{\nu+ 1}(z)}\right]\\
+\frac{1}{2\pi\nu}\left[\stirling{\sin{\pi\nu}}{1-\cos{\pi\nu}}\int z^\nu\,\mathscr{C}_1(z)\,dz\mp\stirling{\sin{\pi\nu}}{1+\cos{\pi\nu}}\int z^\nu\,\mathscr{C}_0(z)\,dz\right],
\end{multline}
where the corresponding integrals of the cylinder functions can be found in \cite[Sections 1.8.1, 1.9.1, and 1.10.1]{Pru86b} or \cite[Section 3.9]{Luk62}.

(V) Let us introduce the notation $\mathscr{S}_{\mu,\nu}(z)=c_1 s_{\mu,\nu}(z)+c_2 S_{\mu,\nu}(z)$, where $s_{\mu,\nu}(z)$ and $S_{\mu,\nu}(z)$ are the Lommel functions of the first and second kind, respectively, $c_i$ are arbitrary complex constants, and the principal branches are assumed.
Note that if either of the numbers $\mu\pm\nu$ is an odd negative integer, $s_{\mu,\nu}(z)$ is not defined. Let $\sigma(z)=\mathscr{S}_{\mu,0}(z)$. Then, using the Lommel differential equation \cite[Section 10.7, Equation (1)]{Wat95} and the relation \cite[Section 3.3, Equation (3)]{Luk62}, we obtain
\begin{multline}\label{I:J-E:3S}
\int z^{\nu}\,\mathscr{S}_{\mu-1,1}(z)\,\stirling{\mathbf{J}_\nu(z)}{\mathbf{E}_\nu(z)}\,dz=-\frac{c_1+c_2}{2\nu(\mu-1)}\int z^{\nu+\mu}\,\stirling{\mathbf{J}_\nu(z)}{\mathbf{E}_\nu(z)}\,dz\\
+\frac{z^{1+\nu}}{2\nu}\,\left[\mathscr{S}_{\mu-1,1}(z)\,\stirling{\mathbf{J}_\nu(z)}{\mathbf{E}_\nu(z)}+\frac{1}{\mu-1}\mathscr{S}_{\mu,0}(z)\,\stirling{\mathbf{J}_{\nu+ 1}(z)}{\mathbf{E}_{\nu+ 1}(z)}\right]\\
+\frac{1}{2\pi\nu}\stirling{\sin{\pi\nu}}{1-\cos{\pi\nu}}\int z^\nu\,\mathscr{S}_{\mu-1,1}(z)\,dz\\
\pm\frac{1}{2\pi\nu(\mu-1)}\stirling{\sin{\pi\nu}}{1+\cos{\pi\nu}}\int z^\nu\,\mathscr{S}_{\mu,0}(z)\,dz,
\end{multline}
where $\nu\neq 0$ and $\frac{3-\mu}{2}\notin \mathbb{N}$.

The right-hand side of equation \cref{I:J-E:3S} contains indefinite integrals of the Lommel functions of the first and second kind with respect to the argument. Let us give expressions for them.
Using \cite[Section 3.2, Equation (1)]{Luk62}, \cref{I:FR:1}, and \cref{I:FR:2}, we get the integrals of the Lommel function of the first kind:
\begin{subequations}\label{I:s:1}
\begin{multline}\label{I:s:1a}
\int z^{\alpha}\,s_{\mu,\nu}(z)\,dz
=\frac{z^{\alpha+\mu+2}}{[\alpha+\mu+2][(\mu+1)^2-\nu^2]}\\
\times\HyperGeom{2}{3}{-\frac{z^2}{4}}{\frac{\alpha+\mu}{2}+1,1}{\frac{\alpha+\mu}{2}+2,\frac{\mu-\nu+3}{2},\frac{\mu+\nu+3}{2}}
\qquad\left[-\frac{\alpha+\mu}{2}\notin\mathbb{N}\right],
\end{multline}
and
\begin{multline}\label{I:s:1b}
\int z^{-\mu-2n}\,s_{\mu,\nu}(z)\,dz
=-\frac{z^{2-2n}}{8}\,\Gamma\left(\frac{\mu+\nu+1}{2}\right)\Gamma\left(\frac{\mu-\nu+1}{2}\right)\\
\times\MeijerG{2}{1}{2}{4}{\frac{z^2}{4}}{0,n}{0, n-1,\frac{\nu-\mu-1}{2},-\frac{\nu+\mu+1}{2}}\qquad[n\in\mathbb{N}].
\end{multline}
\end{subequations}
Compare \cref{I:s:1a,I:s:1b} with \cite[Equation (5.4)]{Con16}, \cite[Equation (1.6.1.1)]{Pru90}.

Indefinite integrals of the Lommel function of the second kind with respect to the argument can be found according to \cite[Section 3.2, Equation (2)]{Luk62} or \cite[Equation (5.6)]{Con16}:
\begin{multline}\label{I:S:1}
\int z^{\alpha}\,S_{\mu,\nu}(z)\,dz
=\int z^{\alpha}\,s_{\mu,\nu}(z)\,dz
+2^{\mu-1}\,\Gamma\left(\frac{\mu+\nu+1}{2}\right)\Gamma\left(\frac{\mu-\nu+1}{2}\right)\\
\times\left[\sin{\frac{(\mu-\nu)\pi}{2}}\int z^\alpha\, J_\nu(z)\,dz-\cos{\frac{(\mu-\nu)\pi}{2}}\int z^\alpha\, Y_\nu(z)\,dz\right].
\end{multline}

Let us emphasize once again that expressions \cref{I:s:1a}, \cref{I:s:1b}, and \cref{I:S:1} are valid when neither of the numbers $\mu\pm\nu$ is an odd negative integer.

(VI) By choosing $\sigma(z)=z^{\alpha-\nu}$, we obtain recurrence formulas for integrals of the form \cref{I:J:1a,I:E:1a} as $\alpha\neq 0,-1$
\begin{multline}\label{I:J-E:4}
\int z^{\alpha+1}\,\stirling{\mathbf{J}_\nu(z)}{\mathbf{E}_\nu(z)}\,dz
=(\nu^2-\alpha^2)\int z^{\alpha-1}\,\stirling{\mathbf{J}_\nu(z)}{\mathbf{E}_\nu(z)}\,dz\\
+ (\alpha-\nu)\,z^\alpha\,\stirling{\mathbf{J}_\nu(z)}{\mathbf{E}_\nu(z)}
+z^{\alpha+1}\,\stirling{\mathbf{J}_{\nu+ 1}(z)}{\mathbf{E}_{\nu+ 1}(z)}\\
+\frac{\alpha-\nu}{\pi\alpha}\,z^\alpha\,\stirling{\sin{\pi\nu}}{1-\cos{\pi\nu}}
\pm\frac{z^{\alpha+1}}{\pi(\alpha+1)}\,\stirling{\sin{\pi\nu}}{1+\cos{\pi\nu}}.
\end{multline}

When $\alpha$ differs from $\nu$ by a non-negative even integer, using \cite[Section 3.2, Equation (7)]{Luk69a} for partial sums of the generalized hypergeometric series, we have 
\begin{multline}\label{I:J-E:5}
\int z^{\nu+2n+1}\,\stirling{\mathbf{J}_\nu(z)}{\mathbf{E}_\nu(z)}\,dz\\
=z^{\nu+2n}\Biggl[
2n\,\HyperGeom{3}{0}{-\frac{4}{z^2}}{1-n,1,-n-\nu}{\text{---}}\stirling{\mathbf{J}_\nu(z)}{\mathbf{E}_\nu(z)}\\
+z\,\HyperGeom{3}{0}{-\frac{4}{z^2}}{-n,1,-n-\nu}{\text{---}}\stirling{\mathbf{J}_{\nu+ 1}(z)}{\mathbf{E}_{\nu+ 1}(z)}\\
\pm\frac{z}{\pi(\nu+2n+1)}\,\HyperGeom{4}{1}{-\frac{4}{z^2}}{-n,1,-n-\nu,-n-\frac{\nu+1}{2}}{1-n-\frac{\nu+1}{2}}\stirling{\sin{\pi\nu}}{1+\cos{\pi\nu}}\\
+\frac{2n}{\pi(\nu+2n)}\,\HyperGeom{4}{1}{-\frac{4}{z^2}}{1-n,1,-n-\nu,-n-\frac{\nu}{2}}{1-n-\frac{\nu}{2}}\stirling{\sin{\pi\nu}}{1-\cos{\pi\nu}}
\Biggr],
\end{multline}
where $n\in\mathbb{N}_0$ and $\nu\neq0,-1,\ldots,-2n-1$.

\section{Integrals involving two Anger/Weber functions\label{res2}}

From equations \cref{DE,DE:J}, we have
\begin{equation}
z\frac{d^2 \mathbf{J}_\nu(az)}{dz^2}+\frac{d \mathbf{J}_\nu(az)}{dz}+\left(a^2z-\frac{\nu^2}{z}\right)\mathbf{J}_\nu(az)=\frac{\sin {\pi\nu}}{\pi}\left(a-\frac{\nu}{z}\right),
\end{equation}
\begin{equation}
z\frac{d^2 \mathbf{J}_\mu(bz)}{dz^2}+\frac{d \mathbf{J}_\mu(bz)}{dz}+\left(b^2z-\frac{\mu^2}{z}\right)\mathbf{J}_\mu(bz)=\frac{\sin {\pi\mu}}{\pi}\left(b-\frac{\mu}{z}\right).
\end{equation}

Extending Lommel's method \cite{Lom79} to inhomogeneous equations, we multiply these identities by $\mathbf{J}_\mu(bz)$ and $\mathbf{J}_\nu(az)$, respectively, subtract one from the other, and integrate the result with respect to $z$. Then, we obtain
\begin{multline}\label{I:JJ:5}
\int\left[(a^2-b^2)z+\frac{\mu^2-\nu^2}{z}\right]\mathbf{J}_\nu(az)\mathbf{J}_\mu(bz)\,dz\\
=z\left[\mathbf{J}_\nu(az)\frac{d \mathbf{J}_\mu(bz)}{dz}-\mathbf{J}_\mu(bz)\frac{d \mathbf{J}_\nu(az)}{dz}\right]\\
+\frac{\sin {\pi\nu}}{\pi}\int\left(a-\frac{\nu}{z}\right)\mathbf{J}_\mu(bz)\,dz-\frac{\sin {\pi\mu}}{\pi}\int\left(b-\frac{\mu}{z}\right)\mathbf{J}_\nu(az)\,dz.
\end{multline}

According to \cref{JD2}, we get
\begin{multline}\label{I:JJ:6}
\int\left[(a^2-b^2)z+\frac{\mu^2-\nu^2}{z}\right]\mathbf{J}_\nu(az)\mathbf{J}_\mu(bz)\,dz\\
=z\left[a\mathbf{J}_{\nu+1}(az)\mathbf{J}_\mu(bz)-b\mathbf{J}_\nu(az)\mathbf{J}_{\mu+1}(bz)\right]\\
+(\mu-\nu)\mathbf{J}_\nu(az)\mathbf{J}_\mu(bz)+\frac{\sin {\pi\nu}}{\pi}\,\mathbf{J}_\mu(bz)-\frac{\sin {\pi\mu}}{\pi}\,\mathbf{J}_\nu(az)\\
+\frac{\sin {\pi\nu}}{\pi}\int\left(a-\frac{\nu}{z}\right)\mathbf{J}_\mu(bz)\,dz-\frac{\sin {\pi\mu}}{\pi}\int\left(b-\frac{\mu}{z}\right)\mathbf{J}_\nu(az)\,dz.
\end{multline}
Note that the integrals on the right-hand side of \cref{I:JJ:6} were already found in \cref{res1}.

Let $\nu=\mu$ in \cref{I:JJ:6}. Then, for $a\neq \pm b$ we find
\begin{multline}\label{I:JJ:7}
\int z\,\mathbf{J}_\nu(az)\mathbf{J}_\nu(bz)\,dz
=\frac{z}{a^2-b^2}\left[a\mathbf{J}_{\nu+1}(az)\mathbf{J}_\nu(bz)-b\mathbf{J}_\nu(az)\mathbf{J}_{\nu+1}(bz)\right]\\
+\frac{\sin {\pi\nu}}{\pi(a^2-b^2)}\left[\mathbf{J}_\nu(bz)-\mathbf{J}_\nu(az)+\int\left\{\left(a-\frac{\nu}{z}\right)\mathbf{J}_\nu(bz)-\left(b-\frac{\nu}{z}\right)\mathbf{J}_\nu(az)\right\}dz\right].
\end{multline}

To obtain the integral of the square of the Anger function, we consider the limit $b\to a$ in \cref{I:JJ:7} and assume for simplicity that $a=1$. Applying l'H\^{o}pital's rule, using \cref{JD2} and integrating by parts, we have 
\begin{multline}\label{I:JJ:8}
\int z\,\mathbf{J}_\nu^2(z)\,dz
=z\left\{-\nu\mathbf{J}_{\nu+1}(z)\mathbf{J}_\nu(z)+\frac{z}{2}\left[\mathbf{J}_{\nu+1}^2(z)+\mathbf{J}_\nu^2(z)\right]\right\}\\
+\frac{\sin {\pi\nu}}{\pi}\left\{z\left[\mathbf{J}_{\nu+1}(z)-\mathbf{J}_\nu(z)\right]+\int\mathbf{J}_\nu(z)\,dz\right\}.
\end{multline}

Now let $a=b=1$ in \cref{I:JJ:6}. Then, for $\nu\neq \pm\mu$ we get
\begin{multline}\label{I:JJ:9}
\int\mathbf{J}_\nu(z)\mathbf{J}_\mu(z)\,\frac{dz}{z}
=\frac{z}{\mu^2-\nu^2}\left[\mathbf{J}_{\nu+1}(z)\mathbf{J}_\mu(z)-\mathbf{J}_\nu(z)\mathbf{J}_{\mu+1}(z)\right]\\
+\frac{1}{\mu+\nu}\mathbf{J}_\nu(z)\mathbf{J}_\mu(z)
+\frac{\sin {\pi\nu}}{\pi(\mu^2-\nu^2)}\left[\mathbf{J}_\mu(z)+\int\left(1-\frac{\nu}{z}\right)\mathbf{J}_\mu(z)\,dz\right]\\
-\frac{\sin {\pi\mu}}{\pi(\mu^2-\nu^2)}\left[\mathbf{J}_\nu(z)+\int\left(1-\frac{\mu}{z}\right)\mathbf{J}_\nu(z)\,dz\right].
\end{multline}

Here, the case $\nu=\mu$ is somewhat more complicated, and the resulting expression will contain the derivatives of the Anger function with respect to the order. Using l'H\^{o}pital's rule, we obtain for $\nu\neq 0$
\begin{multline}\label{I:JJ:10}
\int\mathbf{J}_\nu^2(z)\,\frac{dz}{z}
=\frac{z}{2\nu}\left[\mathbf{J}_{\nu+1}(z)\frac{\partial\mathbf{J}_\nu(z)}{\partial \nu}-\mathbf{J}_\nu(z)\frac{\partial\mathbf{J}_{\nu+1}(z)}{\partial \nu}\right]
+\frac{1}{2\nu}\mathbf{J}_\nu^2(z)\\
+\frac{\sin {\pi\nu}}{2\pi\nu}\left[\frac{\partial\mathbf{J}_\nu(z)}{\partial \nu}+\int\left(1-\frac{\nu}{z}\right)\frac{\partial\mathbf{J}_\nu(z)}{\partial \nu}\,dz+\int\mathbf{J}_\nu(z)\,\frac{dz}{z}\right]\\
-\frac{\cos {\pi\nu}}{2\nu}\left[\mathbf{J}_\nu(z)+\int\left(1-\frac{\nu}{z}\right)\mathbf{J}_\nu(z)\,dz\right].
\end{multline}
However, it should be noted that convenient expressions for the mentioned derivatives are known only for certain values of the order (see \cite[Section 1.16.2]{Bry08} and \cite[Chapter 3]{Ape20}).

In the special case of integer orders, the integrals given above are reduced to Lommel's integrals for Bessel functions of the first kind \cite{Lom79} in accordance with relation \cref{spec:Jnz}.

Similarly, using \cref{DE,DE:E,ED2}, we can derive integrals containing two Weber functions
\begin{multline}\label{I:EE:6}
\int\left[(a^2-b^2)z+\frac{\mu^2-\nu^2}{z}\right]\mathbf{E}_\nu(az)\mathbf{E}_\mu(bz)\,dz\\
=z\left[a\mathbf{E}_{\nu+1}(az)\mathbf{E}_\mu(bz)-b\mathbf{E}_\nu(az)\mathbf{E}_{\mu+1}(bz)\right]\\
+(\mu-\nu)\mathbf{E}_\nu(az)\mathbf{E}_\mu(bz)+\frac{1-\cos {\pi\nu}}{\pi}\,\mathbf{E}_\mu(bz)-\frac{1-\cos {\pi\mu}}{\pi}\,\mathbf{E}_\nu(az)\\
-\frac{1}{\pi}\int\left[a+\frac{\nu}{z}+\left(a-\frac{\nu}{z}\right)\cos {\pi\nu}\right]\mathbf{E}_\mu(bz)\,dz\\
+\frac{1}{\pi}\int\left[b+\frac{\mu}{z}+\left(b-\frac{\mu}{z}\right)\cos {\pi\mu}\right]\mathbf{E}_\nu(az)\,dz,
\end{multline}
\begin{multline}\label{I:EE:7}
\int z\,\mathbf{E}_\nu(az)\mathbf{E}_\nu(bz)\,dz
=\frac{z}{a^2-b^2}\left[a\mathbf{E}_{\nu+1}(az)\mathbf{E}_\nu(bz)-b\mathbf{E}_\nu(az)\mathbf{E}_{\nu+1}(bz)\right]\\
+\frac{1-\cos {\pi\nu}}{\pi(a^2-b^2)}\left\{\mathbf{E}_\nu(bz)-\mathbf{E}_\nu(az)-\nu\int\left[\mathbf{E}_\nu(bz)-\mathbf{E}_\nu(az)\right]\frac{dz}{z}\right\}\\
-\frac{1+\cos {\pi\nu}}{\pi(a^2-b^2)}\int\left[a\mathbf{E}_\nu(bz)-b\mathbf{E}_\nu(az)\right]dz\qquad[a\neq \pm b],
\end{multline}
\begin{multline}\label{I:EE:8}
\int z\,\mathbf{E}_\nu^2(z)\,dz
=z\left\{-\nu\mathbf{E}_{\nu+1}(z)\mathbf{E}_\nu(z)+\frac{z}{2}\left[\mathbf{E}_{\nu+1}^2(z)+\mathbf{E}_\nu^2(z)\right]\right\}\\
+\frac{1-\cos {\pi\nu}}{\pi}\,z\,\mathbf{E}_{\nu+1}(z)
+\frac{1+\cos {\pi\nu}}{\pi}\left\{z\,\mathbf{E}_\nu(z)-\int\mathbf{E}_\nu(z)\,dz\right\},
\end{multline}
\begin{multline}\label{I:EE:9}
\int\mathbf{E}_\nu(z)\mathbf{E}_\mu(z)\,\frac{dz}{z}
=\frac{z}{\mu^2-\nu^2}\left[\mathbf{E}_{\nu+1}(z)\mathbf{E}_\mu(z)-\mathbf{E}_\nu(z)\mathbf{E}_{\mu+1}(z)\right]
\\
+\frac{1}{\mu+\nu}\mathbf{E}_\nu(z)\mathbf{E}_\mu(z)
+\frac{1-\cos {\pi\nu}}{\pi(\mu^2-\nu^2)}\left[\mathbf{E}_\mu(z)-\nu\int\mathbf{E}_\mu(z)\,\frac{dz}{z}\right]\\
-\frac{1-\cos {\pi\mu}}{\pi(\mu^2-\nu^2)}\left[\mathbf{E}_\nu(z)-\mu\int\mathbf{E}_\nu(z)\,\frac{dz}{z}\right]\\
-\frac{1+\cos {\pi\nu}}{\pi(\mu^2-\nu^2)}\int\mathbf{E}_\mu(z)\,dz
+\frac{1+\cos {\pi\mu}}{\pi(\mu^2-\nu^2)}\int\mathbf{E}_\nu(z)\,dz\quad[\nu\neq\pm\mu],
\end{multline}
and
\begin{multline}\label{I:EE:10}
\int\mathbf{E}_\nu^2(z)\,\frac{dz}{z}
=\frac{z}{2\nu}\left[\mathbf{E}_{\nu+1}(z)\frac{\partial\mathbf{E}_\nu(z)}{\partial\nu}-\mathbf{E}_\nu(z)\frac{\partial\mathbf{E}_{\nu+1}(z)}{\partial\nu}\right]
+\frac{1}{2\nu}\mathbf{E}_\nu^2(z)\\
-\frac{1+\cos {\pi\nu}}{2\pi\nu}\int\frac{\partial\mathbf{E}_\nu(z)}{\partial\nu}\,dz
-\frac{\sin {\pi\nu}}{2\nu}\left[\mathbf{E}_\nu(z)+\int\left(1-\frac{\nu}{z}\right)\mathbf{E}_\nu(z)\,dz\right]\\
+\frac{1-\cos {\pi\nu}}{2\pi\nu}\left[\frac{\partial\mathbf{E}_\nu(z)}{\partial\nu}-\nu\int\frac{\partial\mathbf{E}_\nu(z)}{\partial\nu}\,\frac{dz}{z}+\int\mathbf{E}_\nu(z)\,\frac{dz}{z}\right]
\qquad[\nu\neq 0].
\end{multline}

Next, we present indefinite integrals involving the product of the Anger and Weber functions, obtained in a similar manner:
\begin{multline}\label{I:JE:6}
\int\left[(a^2-b^2)z+\frac{\mu^2-\nu^2}{z}\right]\mathbf{J}_\nu(az)\mathbf{E}_\mu(bz)\,dz\\
=z\left[a\mathbf{J}_{\nu+1}(az)\mathbf{E}_\mu(bz)-b\mathbf{J}_\nu(az)\mathbf{E}_{\mu+1}(bz)\right]\\
+(\mu-\nu)\mathbf{J}_\nu(az)\mathbf{E}_\mu(bz)+\frac{\sin {\pi\nu}}{\pi}\,\mathbf{E}_\mu(bz)-\frac{1-\cos {\pi\mu}}{\pi}\,\mathbf{J}_\nu(az)\\
+\frac{\sin {\pi\nu}}{\pi}\int\left(a-\frac{\nu}{z}\right)\mathbf{E}_\mu(bz)\,dz
+\frac{1}{\pi}\int\left[b+\frac{\mu}{z}+\left(b-\frac{\mu}{z}\right)\cos {\pi\mu}\right]\mathbf{J}_\nu(az)\,dz,
\end{multline}
\begin{multline}\label{I:JE:7}
\int z\,\mathbf{J}_\nu(az)\mathbf{E}_\nu(bz)\,dz
=\frac{z}{a^2-b^2}\left[a\mathbf{J}_{\nu+1}(az)\mathbf{E}_\nu(bz)-b\mathbf{J}_\nu(az)\mathbf{E}_{\nu+1}(bz)\right]\\
-\frac{1-\cos {\pi\nu}}{\pi(a^2-b^2)}\left[\mathbf{J}_\nu(az)-\nu\int\mathbf{J}_\nu(az)\,\frac{dz}{z}\right]
+\frac{1+\cos {\pi\nu}}{\pi(a^2-b^2)}\,b\int\mathbf{J}_\nu(az)\,dz\\
+\frac{\sin {\pi\nu}}{\pi(a^2-b^2)}\left[\mathbf{E}_\nu(bz)+\int\left(a-\frac{\nu}{z}\right)\mathbf{E}_\nu(bz)\,dz\right]
\qquad[a\neq \pm b],
\end{multline}
\begin{multline}\label{I:JE:8}
\int z\,\mathbf{J}_\nu(z)\mathbf{E}_\nu(z)\,dz
=\frac{z}{2}\biggl\{-\nu\left[\mathbf{J}_{\nu+1}(z)\mathbf{E}_\nu(z)+\mathbf{E}_{\nu+1}(z)\mathbf{J}_\nu(z)\right]\\
+z\left[\mathbf{J}_{\nu+1}(z)\mathbf{E}_{\nu+1}(z)+\mathbf{J}_\nu(z)\mathbf{E}_\nu(z)\right]\biggr\}\\
+\frac{1-\cos {\pi\nu}}{2\pi}\,z\,\mathbf{J}_{\nu+1}(z)
+\frac{1+\cos {\pi\nu}}{2\pi}\left\{z\,\mathbf{J}_\nu(z)-\int\mathbf{J}_\nu(z)\,dz\right\}\\
+\frac{\sin {\pi\nu}}{2\pi}\left\{z\left[\mathbf{E}_{\nu+1}(z)-\mathbf{E}_\nu(z)\right]+\int\mathbf{E}_\nu(z)\,dz\right\},
\end{multline}
\begin{multline}\label{I:JE:9}
\int \mathbf{J}_\nu(z)\mathbf{E}_\mu(z)\,\frac{dz}{z}
=\frac{z}{\mu^2-\nu^2}\left[\mathbf{J}_{\nu+1}(z)\mathbf{E}_\mu(z)-\mathbf{J}_\nu(z)\mathbf{E}_{\mu+1}(z)\right]
\\
-\frac{1-\cos {\pi\mu}}{\pi(\mu^2-\nu^2)}\left[\mathbf{J}_\nu(z)-\mu\int\mathbf{J}_\nu(z)\,\frac{dz}{z}\right]
+\frac{1+\cos {\pi\mu}}{\pi(\mu^2-\nu^2)}\int\mathbf{J}_\nu(z)\,dz\\
+\frac{1}{\mu+\nu}\mathbf{J}_\nu(z)\mathbf{E}_\mu(z)
+\frac{\sin {\pi\nu}}{\pi(\mu^2-\nu^2)}\left[\mathbf{E}_\mu(z)+\int\left(1-\frac{\nu}{z}\right)\mathbf{E}_\mu(z)\,dz\right]
\qquad[\nu\neq\pm\mu],
\end{multline}
and
\begin{multline}\label{I:JE:10}
\int \mathbf{J}_\nu(z)\mathbf{E}_\nu(z)\,\frac{dz}{z}
=\frac{z}{2\nu}\left[\mathbf{J}_{\nu+1}(z)\frac{\partial\mathbf{E}_\nu(z)}{\partial\nu}-\mathbf{J}_\nu(z)\frac{\partial\mathbf{E}_{\nu+1}(z)}{\partial\nu}\right]\\
+\frac{1}{2\nu}\mathbf{J}_\nu(z)\mathbf{E}_\nu(z)
+\frac{1-\cos {\pi\nu}}{2\pi\nu}\int\mathbf{J}_\nu(z)\,\frac{dz}{z}
-\frac{\sin {\pi\nu}}{2\nu}\left[\mathbf{J}_\nu(z)+\int\left(1-\frac{\nu}{z}\right)\mathbf{J}_\nu(z)\,dz\right]\\
+\frac{\sin {\pi\nu}}{2\pi\nu}\left[\frac{\partial\mathbf{E}_\nu(z)}{\partial\nu}+\int\left(1-\frac{\nu}{z}\right)\frac{\partial\mathbf{E}_\nu(z)}{\partial\nu}\,dz\right]\qquad[\nu\neq 0].
\end{multline}

Finally, we derive another integrals involving the squares of the Anger and Weber functions.

Using \cref{JD2}, it can be shown that
\begin{multline}\label{J2vD}
\frac{z}{2}\,\frac{d}{dz}\left[\mathbf{J}_{\nu}^2(z)+\mathbf{J}_{\nu+1}^2(z)\right]=\nu\mathbf{J}_{\nu}^2(z)-(\nu+1)\mathbf{J}_{\nu+1}^2(z)\\
-\frac{\sin {\pi\nu}}{\pi}\left[\mathbf{J}_{\nu}(z)+\mathbf{J}_{\nu+1}(z)\right].
\end{multline}

Multiplying \cref{J2vD} by $z^{-1}$ and integrating with respect to $z$, we obtain the following recurrence relation 
\begin{multline}\label{I:JJ:11}
(\nu+1)\int\mathbf{J}_{\nu+1}^2(z)\,\frac{dz}{z}=\nu\int\mathbf{J}_{\nu}^2(z)\,\frac{dz}{z} -\frac{1}{2}\left[\mathbf{J}_{\nu}^2(z)+\mathbf{J}_{\nu+1}^2(z)\right]\\
-\frac{\sin {\pi\nu}}{\pi}\int\left[\mathbf{J}_{\nu}(z)+\mathbf{J}_{\nu+1}(z)\right]\,\frac{dz}{z}.
\end{multline}

Repeating the same procedure with factors $z^{\pm(2\nu+1)}$, we find for $\nu\neq -1/2$
\begin{multline}\label{I:JJ:12}
\int z^{2\nu+1}\,\mathbf{J}_{\nu}^2(z)\,dz=\frac{z^{2\nu+2}}{2(2\nu+1)}\left[\mathbf{J}_{\nu}^2(z)+\mathbf{J}_{\nu+1}^2(z)\right]\\
+\frac{\sin {\pi\nu}}{\pi(2\nu+1)}\int z^{2\nu+1}\left[\mathbf{J}_{\nu}(z)+\mathbf{J}_{\nu+1}(z)\right]\,dz,
\end{multline}
and
\begin{multline}\label{I:JJ:13}
\int z^{-2\nu-1}\,\mathbf{J}_{\nu+1}^2(z)\,dz=-\frac{z^{-2\nu}}{2(2\nu+1)}\left[\mathbf{J}_{\nu}^2(z)+\mathbf{J}_{\nu+1}^2(z)\right]\\
-\frac{\sin {\pi\nu}}{\pi(2\nu+1)}\int z^{-2\nu-1}\left[\mathbf{J}_{\nu}(z)+\mathbf{J}_{\nu+1}(z)\right]\,dz.
\end{multline}

The integrals containing a single Anger function on the right-hand sides of \cref{I:JJ:11,I:JJ:12,I:JJ:13} were already found in \cref{res1}.

Applying formula \cref{I:JJ:11} $n$ times, we get
\begin{multline}\label{I:JJ:11n}
(\nu+n)\int\mathbf{J}_{\nu+n}^2(z)\,\frac{dz}{z}=\nu\int\mathbf{J}_{\nu}^2(z)\,\frac{dz}{z} -\frac{1}{2}\left[\mathbf{J}_{\nu}^2(z)+\mathbf{J}_{\nu+n}^2(z)\right]\\
-\sum_{k=1}^{n-1}\mathbf{J}_{\nu+k}^2(z)
-\frac{\sin {\pi\nu}}{\pi}\int\left[\mathbf{J}_{\nu}(z)-(-1)^{n}\mathbf{J}_{\nu+n}(z)\right]\,\frac{dz}{z}.
\end{multline}

Note that in the case of integer orders these integrals reduce to Lommel's integrals for Bessel functions of the first kind \cite{Lom79} according to \cref{spec:Jnz}.

Using \cref{ED2}, the corresponding indefinite integrals of the Weber functions are obtained in the same way
\begin{multline}\label{I:EE:11n}
(\nu+n)\int\mathbf{E}_{\nu+n}^2(z)\,\frac{dz}{z}=\nu\int\mathbf{E}_{\nu}^2(z)\,\frac{dz}{z} -\frac{1}{2}\left[\mathbf{E}_{\nu}^2(z)+\mathbf{E}_{\nu+n}^2(z)\right]\\-\sum_{k=1}^{n-1}\mathbf{E}_{\nu+k}^2(z)
-\frac{1-\cos {\pi\nu}}{\pi}\int\mathbf{E}_{\nu}(z)\,\frac{dz}{z}\\
+\frac{1-(-1)^n\cos {\pi\nu}}{\pi}\int\mathbf{E}_{\nu+n}(z)\,\frac{dz}{z}\quad[n\in\mathbb{N}],
\end{multline}
\begin{multline}\label{I:EE:12}
\int z^{2\nu+1}\,\mathbf{E}_{\nu}^2(z)\,dz=\frac{z^{2\nu+2}}{2(2\nu+1)}\left[\mathbf{E}_{\nu}^2(z)+\mathbf{E}_{\nu+1}^2(z)\right]\\
+\frac{1-\cos {\pi\nu}}{\pi(2\nu+1)}\int z^{2\nu+1}\,\mathbf{E}_{\nu}(z)\,dz
-\frac{1+\cos {\pi\nu}}{\pi(2\nu+1)}\int z^{2\nu+1}\,\mathbf{E}_{\nu+1}(z)\,dz\quad\left[\nu\neq-\frac{1}{2}\right],
\end{multline}
and
\begin{multline}\label{I:EE:13}
\int z^{-2\nu-1}\,\mathbf{E}_{\nu+1}^2(z)\,dz=-\frac{z^{-2\nu}}{2(2\nu+1)}\left[\mathbf{E}_{\nu}^2(z)+\mathbf{E}_{\nu+1}^2(z)\right]\\
-\frac{1-\cos {\pi\nu}}{\pi(2\nu+1)}\int z^{-2\nu-1}\,\mathbf{E}_{\nu}(z)\,dz
+\frac{1+\cos {\pi\nu}}{\pi(2\nu+1)}\int z^{-2\nu-1}\,\mathbf{E}_{\nu+1}(z)\,dz\quad\left[\nu\neq-\frac{1}{2}\right].
\end{multline}

\section{Concluding remarks\label{conclusion}}

\begin{table}[tbp]
\caption{Particular cases of the integrals from \cref{res1,res2} ($\nu,\mu\in\mathbb{Z}$).\label{tab1}}
{\begin{tabular}{clcl}
\toprule
Integral&\multicolumn{1}{c}{Ref.}&Integral&\multicolumn{1}{c}{Ref.}\\  
\midrule
\cref{I:J:2} & \cite[Equation (1.8.1.21)]{Pru86b}&
\cref{I:E:2}\textsuperscript{u} & \cite[Equation (1.4.1.2)]{Pru90} \\
\cref{I:E:2}\textsuperscript{l} & \cite[Equation (1.4.1.4)]{Pru90}&
\cref{I:J:3exp}\textsuperscript{u} & \cite[Equation (1.8.2.3)]{Pru86b} \\
\cref{I:J:3sincos} & \cite[Equation (1.8.2.5)]{Pru86b} &
\cref{I:J-E:4}\textsuperscript{u} & \cite[Equation (1.8.1.4)]{Pru86b} \\
\cref{I:JJ:7} & \cite[Equation (1.8.3.10)]{Pru86b}&
\cref{I:JJ:8} & \cite[Equation (1.8.3.12)]{Pru86b}\\
\cref{I:JJ:9} & \cite[Equation (1.8.3.18)]{Pru86b}&
\cref{I:JJ:10} & \cite[Equation (1.8.3.16)]{Pru86b}\\
\cref{I:EE:7} & \cite[Equation (1.4.3.4)]{Pru90}&
\cref{I:EE:8} & \cite[Equation (1.4.3.2)]{Pru90}\\
\cref{I:EE:9} & \cite[Equation (1.4.3.5)]{Pru90}&
\cref{I:JE:7} & \cite[Equation (1.4.4.3)]{Pru90}\\
\cref{I:JE:8} & \cite[Equation (1.4.4.1)]{Pru90}&
\cref{I:JE:9} & \cite[Equation (1.4.4.5)]{Pru90}\\
\bottomrule
\multicolumn{4}{l}{\textsuperscript{u}\footnotesize{The upper expression in curly brackets / the upper sign in expression.}}\\
\multicolumn{4}{l}{\textsuperscript{l}\footnotesize{The lower expression in curly brackets / the lower sign in expression.}}
\end{tabular}}
\end{table}

In this paper, we have obtained some indefinite integrals involving the Anger and Weber functions with respect to the argument. It should be noted that in the special case of $\nu,\mu\in\mathbb{Z}$, the integrals under consideration are reduced to known integrals of the Bessel functions of the first kind or/and the Struve functions (see \cref{spec:Jnz,spec:Enz,spec:E-nz}). Some of them are presented in \cref{tab1}. The integrals \cref{I:J:1a,I:E:1a} can be found in \cite[Section 1.5.1]{Pru90}.

\bibliographystyle{amsplain}
\bibliography{AW}

\end{document}